\documentclass[11pt]{amsart}
\usepackage[T1]{fontenc}
\usepackage{lmodern,amsmath,amssymb,mathtools,microtype}
\usepackage[margin=1.12in]{geometry}
\usepackage[hidelinks]{hyperref}
\numberwithin{equation}{section}
\newtheorem{theorem}{Theorem}[section]
\newtheorem{proposition}[theorem]{Proposition}
\newtheorem{lemma}[theorem]{Lemma}
\newtheorem{corollary}[theorem]{Corollary}
\theoremstyle{remark}
\newtheorem{remark}[theorem]{Remark}
\newcommand{\R}{\mathbb R}
\newcommand{\C}{\mathbb C}
\newcommand{\Sph}{\mathbb S^2}
\newcommand{\eps}{\varepsilon}
\newcommand{\norm}[1]{\left\|#1\right\|}

\newcommand{\dd}{\,\mathrm d}
\newcommand{\ii}{i}
\newcommand{\ee}{\mathrm e}
\newcommand{\Rea}{\operatorname{Re}}
\newcommand{\Ima}{\operatorname{Im}}
\title[Non-scattering Schr\"odinger maps]{Non-scattering Schr\"odinger maps below the harmonic-map energy}
\author{Xuyi Wei}
\address{School of Mathematical Sciences, Beihang University, Beijing, China}
\email{weixuyi@buaa.edu.cn}
\hypersetup{pdfauthor={Xuyi Wei}}
\subjclass[2020]{35Q55, 35B40, 35J61, 58E20}
\keywords{Schr\"odinger maps, Landau--Lifshitz equation, traveling waves, scattering, ground states, energy threshold}
\begin{document}
\begin{abstract}
We construct a family of smooth, degree-zero solutions of the energy-critical isotropic Schr\"odinger map equation from the plane into the unit sphere. The solutions move at a constant velocity and simultaneously rotate about the limiting value at spatial infinity. Their construction is based on an exact stereographic reduction and a continuation of the positive radial ground state for the planar focusing cubic nonlinear Schr\"odinger equation. The associated linearization becomes invertible upon imposing two reflection symmetries that remove the translation and phase kernels. In the small-amplitude limit, the Dirichlet energies converge to the squared $L^2$ norm of the cubic ground state. An explicit trial function in the sharp Gagliardo--Nirenberg inequality bounds this limit by $56\pi/15<4\pi$. Despite remaining entirely in a hemisphere, each map retains positive energy on a uniformly translating disk and consequently fails to scatter in either time direction, in any orthonormal-frame formulation of the differentiated fields or in the extrinsic energy formulation. Thus these solutions obstruct the scattering assertion of the unrestricted strong threshold conjecture, without obstructing global regularity.
\end{abstract}
\maketitle

\section{Introduction and main result}
We consider the Schr\"odinger map equation into the round unit sphere,
\begin{equation}\label{eq:SM}
 \partial_t u=u\times\Delta_xu,\qquad u:\R\times\R^2\longrightarrow\Sph\subset\R^3,
\end{equation}
with the normalization
\begin{equation}\label{eq:E}
 E(u)=\frac12\int_{\R^2}|\nabla_x u|^2\dd x.
\end{equation}
Here and throughout, $\Delta=\partial_1^2+\partial_2^2$. The equation is the isotropic, dissipationless Landau--Lifshitz equation, and its intrinsic form is $u_t=J_u\tau(u)$, where $J_uv=u\times v$ and $\tau(u)$ is the tension field. For smooth decaying maps, integration by parts gives
\[
 \frac{\mathrm d}{\mathrm dt} E(u(t))=-\int_{\R^2}\Delta u\cdot(u\times\Delta u)\dd x=0.
\]
Moreover, $u(t,x)\mapsto u(\lambda^2t,\lambda x)$ preserves both the equation and the energy for every $\lambda>0$. Thus two spatial dimensions constitute the energy-critical case.

The local Cauchy theory was developed in several formulations; see, for example, Chang--Shatah--Uhlenbeck \cite{CSU}, Nahmod--Stefanov--Uhlenbeck \cite{NSU}, and McGahagan \cite{McG}. The critical small-data global theory on the sphere was established by Bejenaru--Ionescu--Kenig--Tataru \cite{BIKTsmall}, and the extension to general compact K\"ahler targets was developed by Li \cite{Li}. Large-data results under equivariance are available for both the sphere and hyperbolic plane \cite{BIKTsphere,BIKThyp}. Additional work on dispersed subthreshold data and dynamics near equivariant harmonic maps includes \cite{Smith,BT,BPT}. These results motivate a precise investigation of which localized configurations may obstruct scattering in the absence of symmetry assumptions.

Let $p=(0,0,1)$. For maps tending to $p$ at infinity, the plane may be compactified by a point and the degree is the topological degree of the resulting map $\Sph\to\Sph$. A basic degree-one harmonic map is the inverse stereographic projection. With the normalization \eqref{eq:E} its energy is $4\pi$ (see the computation in Section~\ref{sec:chart}). The strong threshold conjecture in Tataru's survey \cite[Conjecture~3]{Tataru} predicts global well-posedness and scattering for all degree-zero initial maps with energy strictly below twice the degree-one harmonic-map energy, namely $8\pi$. There is no equivariance hypothesis in that conjecture. The present construction addresses specifically its scattering assertion.

The physics literature contains an important precedent. Cooper \cite{Cooper} studied the same isotropic energy using constrained numerical minimization with prescribed momentum and total spin deviation; the resulting configurations translate and precess. His numerical study identifies a branch of localized spin-wave droplets and a transition to skyrmion--antiskyrmion structures. The momentum formulation is related to the conservation laws of Papanicolaou and Tomaras \cite{PT}. Small-amplitude mobile solitons in an easy-axis model were studied approximately in \cite{Iva}. Rigorous constructions of traveling waves for the easy-plane Landau--Lifshitz equation, a different equation containing an anisotropy term, include \cite{LinWei,deLaire}. These works supply relevant context, but the argument below is an exact continuum construction in the isotropic model \eqref{eq:SM}, not an approximation or an anisotropic traveling-wave construction. We make no claim that the physical phenomenon itself is new, or that our profiles are constrained minimizers.

Write $R_\alpha$ for the rotation in $\R^3$ about the $p$-axis through angle $\alpha$, so $R_\alpha p=p$, and let $e_1=(1,0)\in\R^2$. Throughout the article, $Q$ denotes the positive, radial, centered ground state of
\begin{equation}\label{eq:Q}
 -\Delta Q+Q-Q^3=0\quad\text{on }\R^2,
 \qquad Q\in H^1(\R^2;\R).
\end{equation}
We use the classical existence, uniqueness, regularity, and nondegeneracy properties of this ground state; see \cite{Weinstein,Kwong,CGNT}.

\begin{theorem}\label{thm:main}
There exists $\eps_0>0$ such that for every $0<\eps<\eps_0$ there is a nonconstant smooth solution $u_\eps:\R\times\R^2\to\Sph$ of \eqref{eq:SM} with the following properties.
\begin{enumerate}
\item For every $t\in\R$,
\begin{equation}\label{eq:relative}
 u_\eps(t,x)=R_{(1+\eps^2)t}u_\eps(0,x-2te_1).
\end{equation}
In particular $u_\eps$ is global, translating at speed $2$ and precessing at angular frequency $1+\eps^2$.
\item Its image is contained in the open northern hemisphere. For each integer $k\geq0$, $u_\eps-p\in C(\R;H^k(\R^2;\R^3))$, with uniformly bounded spatial $H^k$ norm for fixed $\eps$. It tends to $p$ as $|x|\to\infty$ at each fixed time, and its degree is zero.
\item Its energy satisfies
\begin{equation}\label{eq:mainenergy}
 \lim_{\eps\downarrow0} E(u_\eps)=\norm{Q}_2^2\leq\frac{56\pi}{15}<4\pi.
\end{equation}
Consequently $0<E(u_\eps)<4\pi$ after decreasing $\eps_0$ if necessary.
\item For every orthonormal tangent frame $v_1,v_2$ along $u_\eps$, put
\begin{equation}\label{eq:psi}
 \psi_j(t,x)=\partial_j u_\eps(t,x)\cdot v_1(t,x)
    +\ii\partial_j u_\eps(t,x)\cdot v_2(t,x),\qquad j=1,2.
\end{equation}
There do not exist $f_\pm\in L^2(\R^2;\C^2)$ such that
\begin{equation}\label{eq:scatter}
 \lim_{t\to\pm\infty}\norm{(\psi_1,\psi_2)(t)-\ee^{\ii t\Delta}f_\pm}_{L^2_x}=0.
\end{equation}
The same obstruction applies to extrinsic energy scattering to free differentiated fields.
\end{enumerate}
\end{theorem}

\begin{corollary}\label{cor:conj}
The unrestricted scattering assertion in \cite[Conjecture~3]{Tataru} is false, even for smooth degree-zero initial maps with energy strictly below $4\pi$.
\end{corollary}
The counterexamples are global smooth maps, so they do not resolve the separate large-data global well-posedness question. They also do not contradict the existing equivariant scattering theorems: their energy density moves away from every fixed spatial center. We explain the latter point in Section~\ref{sec:scatter}.

The main idea is to use a slowly varying envelope modulating a nonzero carrier frequency. The leading-order envelope equation is focusing cubic NLS, although the original geometric nonlinearity is a derivative nonlinearity. The crucial point is that the derivative of the carrier is not small relative to the envelope amplitude. The next two sections derive the exact reduced equation and prove that its limiting ground state persists; the final sections establish the energy threshold and non-scattering.

\section{Stereographic coordinates and exact reduction}\label{sec:chart}
\subsection{The metric and the complex structure}
Use the chart $\Phi:\C\to\Sph\setminus\{-p\}$ given by
\begin{equation}\label{eq:chart}
 \Phi(w)=\frac{(2\Rea w,2\Ima w,1-|w|^2)}{1+|w|^2},
 \qquad w=\frac{u_1+\ii u_2}{1+u_3}.
\end{equation}
For completeness, write $w=a+\ii b$, $D=1+a^2+b^2$, and $N=(2a,2b,1-a^2-b^2)$. Then $|N|^2=D^2$, $N\cdot\mathrm dN=D\,\mathrm dD$, and $|\mathrm dN|^2=4(\mathrm da^2+\mathrm db^2)+(\mathrm dD)^2$. Differentiating $\Phi=N/D$ gives
\[
 |\mathrm d\Phi|^2=\frac{|\mathrm dN|^2-(\mathrm dD)^2}{D^2}
 =\frac{4(\mathrm da^2+\mathrm db^2)}{(1+a^2+b^2)^2}.
\]
Thus the pullback metric is conformally Euclidean, with conformal factor $\rho^2=4/(1+|w|^2)^2$. At $w=0$ the oriented coordinate frame maps to $(2,0,0)$ and $(0,2,0)$ at $p$. Since $\Phi$ is conformal and orientation-preserving everywhere, multiplication by $\ii$ on the complex coordinate corresponds to $J_u$ on the tangent plane. Explicitly,
\begin{equation}\label{eq:J}
 \mathrm d\Phi_w(\ii z)=\Phi(w)\times \mathrm d\Phi_w(z),\qquad z\in\C.
\end{equation}

The conformal metric $g_{ab}=\rho^2\delta_{ab}$ has real Christoffel symbols
\[
 \Gamma^\ell_{jk}=\delta^\ell_j\partial_k\log\rho
 +\delta^\ell_k\partial_j\log\rho-\delta_{jk}\partial_\ell\log\rho.
\]
Equivalently, using $\partial_w=\tfrac12(\partial_a-\ii\partial_b)$, its complex Christoffel coefficient is
\begin{equation}\label{eq:christ}
 \Gamma^w_{ww}=\partial_w\log\rho^2
 =-2\partial_w\log(1+w\overline w)=-\frac{2\overline w}{1+|w|^2}.
\end{equation}
The mixed coefficients with upper index $w$ vanish. The tension field in the complex coordinate is consequently
\begin{equation}\label{eq:tension}
 \tau^w(w)=\Delta w-\frac{2\overline w}{1+|w|^2}\sum_{j=1}^2(\partial_j w)^2.
\end{equation}
Notice that $(\partial_j w)^2$ is a complex square and not $|\partial_j w|^2$.

For $|u|=1$, differentiating the constraint twice yields $u\cdot\Delta u=-|\nabla u|^2$. Hence $\tau(u)=\Delta u+|\nabla u|^2u$, which is tangent, and the normal correction disappears when crossed with $u$. Equations \eqref{eq:J}--\eqref{eq:tension} show that \eqref{eq:SM} is equivalent, as long as the chart is valid, to $w_t=\ii\tau^w(w)$, or
\begin{equation}\label{eq:w}
 \ii w_t+\Delta w=\frac{2\overline w}{1+|w|^2}\sum_{j=1}^2(\partial_jw)^2.
\end{equation}
The metric computation also gives the exact energy identity
\begin{equation}\label{eq:Ew}
 E(\Phi(w))=2\int_{\R^2}\frac{|\nabla w|^2}{(1+|w|^2)^2}\dd x.
\end{equation}
In particular, the harmonic map $x\mapsto\Phi(x_1+\ii x_2)$ has $|\nabla w|^2=2$ and energy $4\int_{\R^2}(1+|x|^2)^{-2}\dd x=4\pi$. It is harmonic since $\Delta w=0$ and $(\partial_1w)^2+(\partial_2w)^2=1+\ii^2=0$. This map extends to the compactification and has degree one.

\subsection{Choice of carrier, moving coordinates and amplitude}
The speed $2$ is the group velocity at frequency $e_1$ for the free Schr\"odinger evolution. For a general envelope ansatz $w=A\ee^{\ii(x_1+\omega t)}V(\eps(x-ct e_1))$, the transport contribution in $\ii w_t+\Delta w$ is $\ii\eps(2-c)V_1$. Choosing $c=2$ removes it. To retain a positive mass term in the stationary envelope equation, take $\omega=\eps^2-1$. Finally, since the leading carrier contribution on the right of \eqref{eq:w} has size $A^3$, whereas the remaining linear contribution has size $A\eps^2$, choose $A=\eps/\sqrt2$ to normalize the limiting cubic coefficient to one.

Thus introduce
\begin{equation}\label{eq:ansatz}
 X=\eps(x-2te_1),\qquad \theta=x_1+(\eps^2-1)t,\qquad
 w(t,x)=\frac{\eps}{\sqrt2}\ee^{\ii\theta}V(X).
\end{equation}
Here $V:\R^2\to\C$ is time independent, and $V_j=\partial_{X_j}V$. Put $A=\eps/\sqrt2$. By the chain rule,
\begin{align*}
 w_t&=A\ee^{\ii\theta}\bigl(\ii(\eps^2-1)V-2\eps V_1\bigr),\\
 \partial_{x_1}w&=A\ee^{\ii\theta}(\ii V+\eps V_1),&
 \partial_{x_2}w&=A\ee^{\ii\theta}\eps V_2,\\
 \partial_{x_1}^2w&=A\ee^{\ii\theta}(-V+2\ii\eps V_1+\eps^2 V_{11}),&
 \partial_{x_2}^2w&=A\ee^{\ii\theta}\eps^2 V_{22}.
\end{align*}
Adding the time and spatial terms gives the exact cancellation
\begin{align}
 (\ii\partial_t+\Delta_x)w
 &=A\ee^{\ii\theta}\left[(1-\eps^2)V-2\ii\eps V_1-V
       +2\ii\eps V_1+\eps^2\Delta_XV\right]\notag\\
 &=\frac{\eps^3}{\sqrt2}\ee^{\ii\theta}(\Delta_XV-V).
 \label{eq:lhs}
\end{align}
On the other hand,
\[
 \frac{2\overline w}{1+|w|^2}\sum_j(\partial_j w)^2
 =\frac{2A^3\ee^{\ii\theta}\overline V}{1+A^2|V|^2}
 \left[(\ii V+\eps V_1)^2+\eps^2 V_2^2\right].
\]
Since $2A^3=\eps^3/\sqrt2$, division by the common nonzero factor shows that for every $\eps>0$ the equation \eqref{eq:w} holds if and only if
\begin{equation}\label{eq:F}
 F(\eps,V):=\Delta_XV-V-
 \frac{\overline V\left[(\ii V+\eps V_1)^2+\eps^2 V_2^2\right]}
 {1+\tfrac12\eps^2|V|^2}=0.
\end{equation}
The expression on the right defines an operator also for $\eps=0$ and for negative real $\eps$. Its principal part is the constant-coefficient elliptic operator $\Delta_X-1$; all other terms involve at most first derivatives.

\subsection{The limiting cubic ground-state equation}
Expanding the numerator in \eqref{eq:F}, we obtain
\begin{equation}\label{eq:Fexp}
 F(\eps,V)=\Delta V-V+
 \frac{|V|^2V-2\ii\eps |V|^2V_1-\eps^2\overline V(V_1^2+V_2^2)}
 {1+\tfrac12\eps^2|V|^2}.
\end{equation}
In particular
\begin{equation}\label{eq:F0}
 F(0,V)=\Delta V-V+|V|^2V,
 \qquad F(0,Q)=0.
\end{equation}
This is precisely the stationary focusing cubic NLS equation. Its focusing sign originates in $(\ii V)^2=-V^2$, the square of the nonzero carrier derivative. The construction therefore does not rely on a focusing zeroth-order term already being present in the original coordinate equation. In the next section we continue the zero $Q$ of $F(0,\cdot)$ to exact zeros of $F(\eps,\cdot)$.

\section{Continuation of the cubic ground state}\label{sec:IFT}
All Sobolev spaces in this section are on $\R^2_X$. Complex Sobolev spaces are regarded as real Banach spaces because the nonlinearity involves complex conjugation.
\subsection{Reflection symmetries}
The linearization of \eqref{eq:F0} at $Q$ has translation and phase kernels. We remove them by imposing symmetries of the full equation rather than projecting away kernel directions with an additional solvability condition. Define the commuting real-linear involutions
\begin{align*}
 (S_1V)(X_1,X_2)&=\overline{V(-X_1,X_2)},\\
 (S_2V)(X_1,X_2)&=V(X_1,-X_2),
\end{align*}
and for $s\geq0$ let
\begin{equation}\label{eq:X}
 \mathcal X^s=\{V\in H^s(\R^2;\C): S_1V=V,\ S_2V=V\}.
\end{equation}
The spaces are closed real subspaces because reflection and conjugation are continuous isometries. For $V=a+\ii b$ the conditions are equivalent to
\begin{align*}
 a(-X_1,X_2)=a(X_1,X_2),&\quad a(X_1,-X_2)=a(X_1,X_2),\\
 b(-X_1,X_2)=-b(X_1,X_2),&\quad b(X_1,-X_2)=b(X_1,X_2).
\end{align*}
In particular $Q\in\mathcal X^s$ for every $s$, by radiality and elliptic regularity.

We verify that $F$ preserves these spaces. Set $r_1X=(-X_1,X_2)$ and $r_2X=(X_1,-X_2)$. For $W=S_1V$ one has
\begin{align*}
 \ii W+\eps W_1&=\ii\overline{V(r_1X)}-\eps\overline{V_1(r_1X)}
 =-\overline{(\ii V+\eps V_1)(r_1X)},\\
 W_2&=\overline{V_2(r_1X)},\qquad
 |W|^2=|V(r_1X)|^2.
\end{align*}
The minus sign disappears after squaring, and $\overline W=V(r_1X)$. Thus the nonlinear expression in \eqref{eq:F} transforms by reflected conjugation, just as the linear part does. For $W=S_2V$, the first factor is $(\ii V+\eps V_1)(r_2X)$ and $W_2=-V_2(r_2X)$, so the sign again disappears. Consequently
\begin{equation}\label{eq:equivF}
 F(\eps,S_jV)=S_jF(\eps,V),\qquad j=1,2.
\end{equation}
This is valid for every real $\eps$ for which the operator is evaluated. It follows that $F$ maps $\R\times\mathcal X^3$ into $\mathcal X^1$.

\subsection{Smoothness in Sobolev spaces}
\begin{lemma}\label{lem:smooth}
There is an open neighborhood of $(0,Q)$ in $\R\times\mathcal X^3$ on which $F$ is a $C^\infty$ map into $\mathcal X^1$.
\end{lemma}
\begin{proof}
In dimension two, $H^2\hookrightarrow L^\infty$ and $H^2$ is a Banach algebra: for $f,g\in H^2$,
\[
 \norm{fg}_{H^2}\leq C\norm f_{H^2}\norm g_{H^2}.
\]
This follows from Leibniz's rule, the $L^\infty$ embedding, and the $H^1\hookrightarrow L^4$ embedding for first derivatives. For $V\in H^3$, both $V$ and $V_j$ belong to $H^2$. All polynomial expressions in these variables and their conjugates therefore depend smoothly on $V$ in $H^2$.

To handle the denominator let $h=\tfrac12\eps^2|V|^2\in H^2$. Restrict to a bounded $H^3$ neighborhood of $Q$ and take $|\eps|$ sufficiently small, so that $\norm h_{H^2}$ is small. In the unital Banach algebra $\C+H^2$ with an equivalent submultiplicative norm, the Neumann series
\[
 (1+h)^{-1}=1+\sum_{n=1}^\infty(-h)^n
\]
converges and defines an analytic function of $h$. Multiplying by the numerator in \eqref{eq:F} shows that the nonlinear term is a smooth $H^2$-valued real map. The linear part is continuous from $H^3$ to $H^1$. Combining these observations and \eqref{eq:equivF} proves the result.
\end{proof}

\subsection{Linearization and invertibility}
The derivative of $V\mapsto |V|^2V$ at the real-valued $Q$ in the direction $a+\ii b$ is $3Q^2a+\ii Q^2b$: indeed $|Q+\delta(a+\ii b)|^2=Q^2+2\delta Qa+O(\delta^2)$ for real $\delta$. Therefore
\begin{equation}\label{eq:lin}
 D_VF(0,Q)(a+\ii b)=-L_+a-\ii L_-b,
\end{equation}
where
\begin{equation}\label{eq:L}
 L_+=-\Delta+1-3Q^2,\qquad L_-=-\Delta+1-Q^2.
\end{equation}
The classical ground-state nondegeneracy identities \cite[Lemmas~2.1--2.2]{CGNT} are
\begin{equation}\label{eq:kernels}
 \ker_{L^2}L_+=\operatorname{span}_{\R}\{\partial_1Q,\partial_2Q\},\qquad
 \ker_{L^2}L_-=\operatorname{span}_{\R}\{Q\},
\end{equation}
where the operators have domain $H^2$ and the kernels are taken over real functions. Differentiating \eqref{eq:Q} confirms that $L_+\partial_jQ=0$, and \eqref{eq:Q} itself gives $L_-Q=0$; the cited spectral theorem states that there are no additional kernel elements. Invertibility of the restricted derivative will not require positivity of $L_+$.

\begin{lemma}\label{lem:iso}
The map $D_VF(0,Q):\mathcal X^3\to\mathcal X^1$ is a bounded real-linear isomorphism.
\end{lemma}
\begin{proof}
We first prove injectivity. Suppose $a+\ii b\in\mathcal X^3$ belongs to the kernel. By \eqref{eq:lin}--\eqref{eq:kernels}, $a=c_1\partial_1Q+c_2\partial_2Q$ and $b=c_3Q$ for real constants $c_j$. Since $a$ is even in $X_1$ and $\partial_1Q$ is odd in $X_1$ whereas $\partial_2Q$ is even, $c_1=0$. Evenness of $a$ in $X_2$ gives $c_2=0$. Oddness of $b$ in $X_1$, and evenness of the nonzero $Q$ in $X_1$, imply $c_3=0$.

For surjectivity, set $A=\Delta-1$ and
\[
 K(a+\ii b)=3Q^2a+\ii Q^2b,
 \qquad D_VF(0,Q)=A+K.
\]
By the Fourier transform, $A:H^3\to H^1$ is invertible with
\[
 \widehat{A^{-1}f}(\xi)=-\frac{\widehat f(\xi)}{1+|\xi|^2},
 \qquad \norm{A^{-1}f}_{H^3}=\norm f_{H^1}
\]
for Bessel-potential norms. It commutes with both involutions, as does its inverse, so it restricts to an isomorphism $\mathcal X^3\to\mathcal X^1$.

We next show that multiplication by $Q^2$ is compact from $H^3$ to $H^1$. The ground state is smooth, and $Q$ and its first derivatives tend to zero at infinity. These properties follow, for example, from elliptic regularity and the standard ground-state decay estimates in \cite{CGNT}. Let $\chi_R(X)=\chi(X/R)$, where $\chi\in C_c^\infty$ is one on the unit ball and zero outside the ball of radius two. The operator $f\mapsto\chi_R Q^2f$ is compact from $H^3$ to $H^1$ by local Rellich compactness on $B(0,2R)$ and multiplication by a smooth compactly supported coefficient. For $b_R=(1-\chi_R)Q^2$, Leibniz's rule gives
\[
 \norm{b_R f}_{H^1}\leq C(\norm{b_R}_\infty+\norm{\nabla b_R}_\infty)\norm f_{H^1}.
\]
The coefficient on the right tends to zero as $R\to\infty$, since $Q$ and $\nabla Q$ vanish at infinity and $\norm{\nabla\chi_R}_\infty\lesssim R^{-1}$. Hence multiplication by $Q^2$ is an operator-norm limit of compact operators. It follows that $K$ is compact, also on the restricted spaces.

Now $D_VF(0,Q)=A(I+A^{-1}K)$ is an isomorphism composed with an identity plus a compact operator, hence Fredholm of index zero. Its injectivity proved above implies surjectivity by the Fredholm alternative. The bounded inverse theorem completes the proof; in particular, for a constant $C$,
\begin{equation}\label{eq:inversebound}
 \norm W_{H^3}\leq C\norm{D_VF(0,Q)W}_{H^1},\qquad W\in\mathcal X^3.
\end{equation}
\end{proof}

\subsection{Implicit function theorem and elliptic regularity}
\begin{proposition}\label{prop:curve}
There exist $\eps_0>0$ and a smooth curve $(-\eps_0,\eps_0)\ni\eps\mapsto V_\eps\in\mathcal X^3$ satisfying $V_0=Q$ and $F(\eps,V_\eps)=0$. This curve is locally unique in the chosen symmetry class, and each $V_\eps$ belongs to $H^k$ for every integer $k\geq0$. Moreover,
\begin{equation}\label{eq:expansion}
 V_\eps=Q-\ii\eps\partial_1Q+O_{H^3}(\eps^2).
\end{equation}
\end{proposition}
\begin{proof}
By \eqref{eq:F0}, $(0,Q)$ is a zero of $F$. Lemmas~\ref{lem:smooth} and \ref{lem:iso} verify all the hypotheses of the real Banach-space implicit function theorem. Thus there are neighborhoods of $0$ and $Q$ and a unique smooth graph of zeros in those neighborhoods. In particular $V_\eps\to Q$ in $H^3$ and $\norm{V_\eps}_{H^3}$ remains bounded for small $|\eps|$.

For elliptic regularity, suppose that $V_\eps\in H^m$ with integer $m\geq3$. Write \eqref{eq:F} as
\[
 (1-\Delta)V_\eps=-\frac{\overline{V_\eps}[(\ii V_\eps+\eps\partial_1V_\eps)^2+\eps^2(\partial_2V_\eps)^2]}
 {1+\tfrac12\eps^2|V_\eps|^2}.
\]
Since $m-1\geq2$, $H^{m-1}$ is an algebra. Each numerator factor lies in $H^{m-1}$. Also, the reciprocal of the denominator is of the form $1+h$ with $h\in H^{m-1}$, by the Sobolev smooth-composition theorem applied to the smooth function of $(\Rea V_\eps,\Ima V_\eps)$ obtained by subtracting one. Its denominator is everywhere at least one for real $\eps$. The right-hand side thus belongs to $H^{m-1}$. The Fourier multiplier $(1+|\xi|^2)^{-1}$ gains two derivatives, giving $V_\eps\in H^{m+1}$. Induction starting with $m=3$ proves the asserted spatial regularity.

For the first-order expansion, differentiate $F(\eps,V_\eps)=0$ at $\eps=0$. From \eqref{eq:Fexp}, $\partial_\eps F(0,Q)=-2\ii Q^2\partial_1Q$. Writing $\dot V_0=a+\ii b$ yields
\[
 L_+a=0,\qquad L_-b=-2Q^2\partial_1Q.
\]
The first equation and symmetry imply $a=0$. Since $L_+\partial_1Q=0$, identity \eqref{eq:L} gives $L_-\partial_1Q=2Q^2\partial_1Q$. Thus $b=-\partial_1Q$ is the unique solution in the odd-even symmetry class by Lemma~\ref{lem:iso}. Taylor's theorem for the smooth $H^3$-valued curve proves \eqref{eq:expansion}.
\end{proof}

\begin{remark}
The expansion shows explicitly why one should allow a complex envelope. A purely real profile would in general not absorb the first-order imaginary derivative term in \eqref{eq:Fexp}. The parity conditions remove precisely the three symmetry zero modes of the limiting problem while leaving the imaginary correction $-\ii\partial_1Q$ available.
\end{remark}

\section{Energy, global regularity and topology}\label{sec:energy}
For $0<\eps<\eps_0$, define $w_\eps$ by \eqref{eq:ansatz} with $V=V_\eps$, and $u_\eps=\Phi(w_\eps)$. Proposition~\ref{prop:curve} and the exact computation in Section~\ref{sec:chart} show that $u_\eps$ solves \eqref{eq:SM} classically wherever it is defined. The denominator of $\Phi$ is everywhere positive, so the formula is well defined for all $t$ and $x$.

\subsection{Exact energy and limiting energy}
The derivatives of $w_\eps$ computed above satisfy
\[
 |\nabla_xw_\eps|^2=\frac{\eps^2}{2}
 \bigl(|\ii V_\eps+\eps\partial_1V_\eps|^2+\eps^2|\partial_2V_\eps|^2\bigr),
 \qquad |w_\eps|^2=\frac{\eps^2}{2}|V_\eps|^2.
\]
Substituting these identities into \eqref{eq:Ew}, and using $\dd x=\eps^{-2}\dd X$ in two dimensions, gives
\begin{equation}\label{eq:EV}
 E(u_\eps)=\int_{\R^2}
 \frac{|\ii V_\eps+\eps\partial_1V_\eps|^2+\eps^2|\partial_2V_\eps|^2}
 {(1+\tfrac12\eps^2|V_\eps|^2)^2}\dd X.
\end{equation}
In particular this expression is independent of $t$.

Let $A_\eps=\ii V_\eps+\eps\partial_1V_\eps$, $B_\eps=\eps\partial_2V_\eps$, and $d_\eps=(1+\tfrac12\eps^2|V_\eps|^2)^{-2}$. Since $V_\eps\to Q$ in $H^3$,
\[
 \norm{A_\eps-\ii Q}_2\to0,\qquad \norm{B_\eps}_2\to0,
 \qquad \norm{d_\eps-1}_\infty\to0.
\]
The last claim uses the uniform $L^\infty$ bound for $V_\eps$ and the elementary inequality $0\leq1-(1+s)^{-2}\leq2s$ for $s\geq0$. In particular,
\begin{align*}
 |E(u_\eps)-\norm Q_2^2|
 &\leq \norm{d_\eps-1}_\infty(\norm{A_\eps}_2^2+\norm{B_\eps}_2^2)\\
 &\quad+\norm{A_\eps-\ii Q}_2(\norm{A_\eps}_2+\norm Q_2)+\norm{B_\eps}_2^2
 \longrightarrow0.
\end{align*}
This proves the energy limit without requiring pointwise domination of the profiles by a fixed integrable function.

In fact \eqref{eq:expansion} gives $A_\eps=\ii Q+2\eps\partial_1Q+O_{L^2}(\eps^2)$ and $B_\eps=O_{L^2}(\eps)$. Since $Q$ and $\partial_1Q$ are real, the first-order cross term in $\norm{A_\eps}_2^2$ is zero. Together with $\norm{d_\eps-1}_\infty=O(\eps^2)$, this yields the optional quantitative refinement
\begin{equation}\label{eq:energyRate}
 E(u_\eps)=\norm Q_2^2+O(\eps^2).
\end{equation}
We do not determine the sign of this correction.

\subsection{An analytic estimate strictly below the harmonic-map threshold}
The sharp planar Gagliardo--Nirenberg inequality of Weinstein \cite{Weinstein}, in the normalization \eqref{eq:Q}, is
\begin{equation}\label{eq:GN}
 \norm h_4^4\leq\frac{2}{\norm Q_2^2}\norm h_2^2\norm{\nabla h}_2^2,
 \qquad h\in H^1(\R^2),
\end{equation}
with equality for $h=Q$. Here is the normalization check. Testing \eqref{eq:Q} with $Q$ gives
\begin{equation}\label{eq:po1}
 \int |\nabla Q|^2+\int Q^2-\int Q^4=0.
\end{equation}
Testing it with $X\cdot\nabla Q$ gives the two-dimensional Pohozaev identity
\begin{equation}\label{eq:po2}
 -\int Q^2+\tfrac12\int Q^4=0.
\end{equation}
Indeed the Laplacian contribution is $(2-d)\norm{\nabla Q}_2^2/2=0$ at $d=2$, while $\int Q(X\cdot\nabla Q)=-d\norm Q_2^2/2$ and $-\int Q^3(X\cdot\nabla Q)=d\norm Q_4^4/4$. These integrations are justified by the decay of $Q$, or by applying cutoffs and taking a limit. Thus
\begin{equation}\label{eq:po3}
 \norm{\nabla Q}_2^2=\norm Q_2^2=\tfrac12\norm Q_4^4.
\end{equation}
The sharp constant, attained at the ground state, is indeed $2/\norm Q_2^2$. Equivalently,
\begin{equation}\label{eq:variational}
 \norm Q_2^2=\inf_{0\neq h\in H^1(\R^2)}
 \frac{2\norm h_2^2\norm{\nabla h}_2^2}{\norm h_4^4}.
\end{equation}

Choose the explicit radial trial function $h(X)=(1+|X|^2)^{-2}$. Writing $r=|X|$ and using polar coordinates gives
\begin{align*}
 \norm h_2^2&=2\pi\int_0^\infty\frac{r}{(1+r^2)^4}\dd r
 =\pi\int_0^\infty(1+s)^{-4}\dd s=\frac{\pi}{3},\\
 \norm h_4^4&=2\pi\int_0^\infty\frac{r}{(1+r^2)^8}\dd r
 =\pi\int_0^\infty(1+s)^{-8}\dd s=\frac{\pi}{7},\\
 \norm{\nabla h}_2^2&=32\pi\int_0^\infty\frac{r^3}{(1+r^2)^6}\dd r
 =16\pi\int_0^\infty\frac{s}{(1+s)^6}\dd s.
\end{align*}
In the last integral use $s=(1+s)-1$ to obtain
\[
 \int_0^\infty\frac{s}{(1+s)^6}\dd s=\frac14-\frac15=\frac1{20},
 \qquad \norm{\nabla h}_2^2=\frac{4\pi}{5}.
\]
Therefore \eqref{eq:variational} gives the rigorous, non-numerical bound
\begin{equation}\label{eq:bound}
 \norm Q_2^2\leq\frac{2(\pi/3)(4\pi/5)}{\pi/7}=\frac{56\pi}{15}
 =4\pi-\frac{4\pi}{15}<4\pi.
\end{equation}
Since $Q$ is nonzero, the limit in \eqref{eq:mainenergy} is positive. By the convergence in \eqref{eq:EV}, after reducing $\eps_0$ the energy of every constructed solution is strictly between zero and $4\pi$. This uses an explicit strict gap and no numerical ground-state approximation.

\subsection{Regularity, decay at infinity and degree}
The uniform $H^3$ bound for $V_\eps$ and Sobolev embedding imply
\begin{equation}\label{eq:amp}
 \sup_{t,x}|w_\eps(t,x)|\leq C\eps<1
\end{equation}
for sufficiently small $\eps$. Formula \eqref{eq:chart} gives $(u_\eps)_3=(1-|w_\eps|^2)/(1+|w_\eps|^2)>0$. Thus the image lies in the northern hemisphere, and $\sup_{t,x}|u_\eps(t,x)-p|=O(\eps)$. Despite the latter smallness, the energy remains of order one: the envelope spreads over spatial area of order $\eps^{-2}$, which compensates for the squared carrier-gradient amplitude of order $\eps^2$.

For fixed $\eps>0$, each $V_\eps$ belongs to $H^k$ for every $k$ by Proposition~\ref{prop:curve}. Translation, dilation by a fixed positive factor, and multiplication by $\ee^{\ii x_1}$ preserve all integer Sobolev spaces. Smooth composition with $\Phi-p$, which vanishes at the origin, gives $u_\eps(t)-p\in H^k$ for all $k$ (for $k=0$ use $|\Phi(w)-p|\leq 2|w|$). Higher time derivatives also exist because all spatial derivatives of the profile exist and the time dependence is explicit.

Every $H^2(\R^2)$ function has a continuous representative vanishing at infinity: approximate it in $H^2$ by smooth compactly supported functions and use the continuous embedding into $L^\infty$. In particular $V_\eps(X)\to0$ at infinity. Thus $u_\eps(t,x)\to p$ as $|x|\to\infty$ for each fixed $t$. The extension to the one-point compactification is homotopic to the constant map via
\begin{equation}\label{eq:homotopy}
 H(s,x)=\Phi(s w_\eps(t,x)),\qquad 0\leq s\leq1,\qquad H(s,\infty)=p.
\end{equation}
This is continuous also at infinity uniformly in $s$, since $|s w_\eps(t,x)|\leq|w_\eps(t,x)|\to0$. It proves that the degree is zero. Finally $E(u_\eps)>0$ implies that $u_\eps(t)$ is nonconstant.

\section{Translation, persistent local energy and failure of scattering}\label{sec:scatter}
\subsection{A relative equilibrium and a moving energy concentration}
The identity $\Phi(\ee^{\ii\alpha}w)=R_\alpha\Phi(w)$ follows directly from \eqref{eq:chart}. By \eqref{eq:ansatz},
\begin{align*}
 w_\eps(0,x-2te_1)&=\frac{\eps}{\sqrt2}\ee^{\ii(x_1-2t)}V_\eps(\eps(x-2te_1)),\\
 w_\eps(t,x)&=\ee^{\ii(1+\eps^2)t}w_\eps(0,x-2te_1).
\end{align*}
This proves \eqref{eq:relative}. Since target rotations are isometries, spatial $H^k$ norms of $u_\eps(t)-p$ are independent of $t$ and continuous in $t$ by the strong continuity of translations and rotations. The rotation and translation also imply pointwise
\begin{equation}\label{eq:rigid}
 |\nabla_xu_\eps(t,x)|^2=|\nabla_xu_\eps(0,x-2te_1)|^2.
\end{equation}
Fix $\eps>0$ in the constructed range. By positivity and finiteness of the energy, there exist $R>0$ and $\eta>0$ such that $\int_{B(0,R)}|\nabla u_\eps(0,x)|^2\dd x\geq\eta$. It follows from \eqref{eq:rigid} that
\begin{equation}\label{eq:local}
 \int_{B(2te_1,R)}|\nabla u_\eps(t,x)|^2\dd x
 =\int_{B(0,R)}|\nabla u_\eps(0,x)|^2\dd x\geq\eta,
 \qquad t\in\R.
\end{equation}
The radius is fixed once $\eps$ is fixed; no radius uniform in the small-amplitude limit is needed. Moreover, for any fixed nonzero $\eps$, $\norm{u_\eps(t)-p}_{L^\infty}=\norm{u_\eps(0)-p}_{L^\infty}>0$ for all $t$. This also rules out uniform convergence to $p$ as time tends to infinity in either direction.

\subsection{A necessary local decay property of free fields}
\begin{lemma}\label{lem:decay}
For every $f\in L^2(\R^2;\C^m)$, every fixed $R>0$, and either sign of time,
\begin{equation}\label{eq:decay}
 \lim_{|t|\to\infty}\sup_{y\in\R^2}
 \norm{\ee^{\ii t\Delta}f}_{L^2(B(y,R))}=0.
\end{equation}
The same assertion holds for finite fixed real-linear combinations of components of free fields, including their real and imaginary parts.
\end{lemma}
\begin{proof}
If $g$ is a Schwartz function, the free Schr\"odinger kernel in dimension two is
\[
 (\ee^{\ii t\Delta}g)(x)=\frac{1}{4\pi\ii t}
 \int_{\R^2}\ee^{\ii|x-z|^2/(4t)}g(z)\dd z,\qquad t\neq0.
\]
Taking absolute values, $\norm{\ee^{\ii t\Delta}g}_\infty\leq(4\pi|t|)^{-1}\norm g_1$. The same bound holds componentwise or with Euclidean vector norm. Therefore, independently of $y$,
\[
 \norm{\ee^{\ii t\Delta}g}_{L^2(B(y,R))}
 \leq |B(0,R)|^{1/2}(4\pi|t|)^{-1}\norm g_1\longrightarrow0.
\]
Given a general $f\in L^2$ and $\delta>0$, choose $g\in\mathcal S$ with $\norm{f-g}_2<\delta$. By unitarity,
\begin{align*}
 \sup_y\norm{\ee^{\ii t\Delta}f}_{L^2(B(y,R))}
 &\leq\norm{\ee^{\ii t\Delta}(f-g)}_2
       +\sup_y\norm{\ee^{\ii t\Delta}g}_{L^2(B(y,R))}\\
 &\leq\delta+|B(0,R)|^{1/2}(4\pi|t|)^{-1}\norm g_1.
\end{align*}
Taking the upper limit in $|t|$ and then letting $\delta\downarrow0$ gives \eqref{eq:decay}. Real and imaginary parts have local norms bounded by that of the complex field; the claim about finite combinations follows from the triangle inequality.
\end{proof}

The uniformity in the center $y$ is essential here. On every fixed spatial disk the energy of a translating localized profile may tend to zero. Such decay is insufficient to conclude scattering. The free evolution has the stronger property \eqref{eq:decay}, which allows the observation disk itself to move arbitrarily with time.

\subsection{Gauge-independent obstruction}
For an orthonormal tangent frame along $u_\eps$, $\partial_j u_\eps$ is tangent because $u_\eps\cdot\partial_j u_\eps=0$. Pythagoras therefore gives the pointwise equality
\begin{equation}\label{eq:invariance}
 |\psi_1|^2+|\psi_2|^2=|\partial_1 u_\eps|^2+|\partial_2u_\eps|^2=|\nabla_xu_\eps|^2.
\end{equation}
This identity does not involve derivatives of the frame and is unaffected by gauge rotations. In particular the argument does not require construction or estimates of a specific gauge. Frames do exist globally for these maps, for instance by using the normalized conformal coordinate vectors on the hemisphere.

Suppose that the forward scattering assertion \eqref{eq:scatter} held for some frame and some $f_+$. Applying \eqref{eq:local} and \eqref{eq:invariance} gives
\begin{align*}
 \eta^{1/2}&\leq\norm{(\psi_1,\psi_2)(t)}_{L^2(B(2te_1,R))}\\
 &\leq\norm{(\psi_1,\psi_2)(t)-\ee^{\ii t\Delta}f_+}_{L^2(\R^2)}
       +\sup_y\norm{\ee^{\ii t\Delta}f_+}_{L^2(B(y,R))}.
\end{align*}
The first term tends to zero by the assumed scattering and the second by Lemma~\ref{lem:decay}. This is impossible. Repeating the argument as $t\to-\infty$ rules out backward scattering as well.

For extrinsic scattering, assume instead that $\nabla u_\eps(t)$ approaches in $L^2$ the spatial gradient of a fixed finite real-linear combination of free Schr\"odinger fields with data in $\dot H^1$. Their derivatives are free evolutions of $L^2$ data, so Lemma~\ref{lem:decay} again implies that their local $L^2$ norm tends to zero uniformly over the disk center. The same contradiction with \eqref{eq:local} follows. This includes the type of extrinsic energy asymptotics described in \cite[Theorem~2 and Remark~2]{DM} and \cite[Section~7.5]{Li}. The argument concerns scattering to free fields, not asymptotic decomposition into coherent states and radiation.

\subsection{Relation to known scattering results}
The examples have a fixed nonzero limiting energy as $\eps\to0$, and thus small pointwise amplitude should not be confused with small critical Sobolev norm. In particular the construction is not a counterexample to the small-critical-data theory \cite{BIKTsmall,Li}. Likewise the Besov smallness criterion in \cite{DM} uses the frequency-summation index first in its notation (see its equation (1.12)); it is not merely a condition of small pointwise amplitude.

To see directly why fixed-center equivariance is excluded, suppose the energy density of a nonconstant example were radial about the same fixed spatial center $a\in\R^2$ at every time. At $t=0$ this density is radial about $a$, while at nonzero $t$ formula \eqref{eq:rigid} makes it radial about $a+2te_1$. If it were also radial about $a$ at this time, invariance under the two half-turns about these distinct centers would give invariance under a nonzero translation. A nonzero nonnegative integrable function cannot be invariant under a nonzero translation (integrate over successive translates of a fundamental strip). This contradiction shows that the solutions do not belong to the fixed-center equivariant classes of \cite{BIKTsphere,BT,BPT}.

All assertions of Theorem~\ref{thm:main} now follow from Proposition~\ref{prop:curve}, Sections~\ref{sec:energy}--\ref{sec:scatter}, and the explicit construction. Since $E(u_\eps)<4\pi<8\pi$ and the maps have degree zero, Corollary~\ref{cor:conj} follows immediately.

\section{Concluding remarks}
The construction identifies an obstruction to energy scattering different from concentration near a nonconstant harmonic map: a translating and precessing localized envelope with image in a contractible neighborhood of the target. Its limiting energy is controlled by the planar focusing cubic ground state, rather than by the energy of a sphere-valued harmonic map. Any unrestricted scattering theorem or rigidity argument for the sphere target must account for such relative equilibria.

There are several questions not settled here. The limiting value $\norm Q_2^2$ is an upper bound on the infimum of energies of non-scattering solutions, but we have not proved that it is the true scattering threshold. We also do not establish stability, classification of all traveling-precessing profiles, or global well-posedness for arbitrary subthreshold data. These issues are logically separate from the explicit obstruction established above.

\section*{Use of artificial intelligence}
During the preparation of this manuscript, the author used GPT-6 Astra to assist with bibliographic searches, some mathematical calculations, the organization of proofs, and language editing. All AI-assisted suggestions were critically reviewed by the author, who takes full responsibility for the mathematical correctness and content of this paper.

\end{document}